\documentclass[12pt,a4paper]{amsart}

\usepackage[english]{babel}
\usepackage{amsmath}
\usepackage{amssymb}
\usepackage{amsfonts}
\usepackage{mathrsfs}
\usepackage{amsthm}
\usepackage{graphicx}
\usepackage{framed}
\usepackage{mdframed}
\usepackage[colorinlistoftodos]{todonotes}
\usepackage{cite}

\usepackage[normalem]{ulem} 

\usepackage[all]{xy}
\usepackage{float}
\usepackage{tikz-cd}

\newtheorem{theorem}{Theorem}[section]
\newtheorem*{theorem*}{Theorem}
\newtheorem{lemma}[theorem]{Lemma}
\newtheorem{proposition}[theorem]{Proposition}

\theoremstyle{definition}
\newtheorem{definition}[theorem]{Definition}

\usepackage{dsfont}
\usepackage{stmaryrd}
\usepackage[scr=boondox]{mathalfa}

\DeclareMathOperator{\ad}{ad}
\DeclareMathOperator{\Ad}{Ad}

\DeclareMathOperator{\Aut}{Aut}

\DeclareMathOperator{\GLin}{GL}

\DeclareMathOperator{\Path}{Path}

\newcommand{\MC}[1]{\omega_{\scriptscriptstyle {#1}}}
\newcommand{\Lt}[1]{\operatorname{L}_{#1}}

\newcommand{\quot}[1]{\mathrm{q}_{\scriptscriptstyle {#1}}}

\DeclareMathOperator{\Diff}{Diff}
\DeclareMathOperator{\Homeo}{Homeo}

\usepackage[all]{xy}

\usepackage[normalem]{ulem}

\DeclareFontEncoding{T3}{}{}
\DeclareFontSubstitution{T3}{cmr}{m}{n}
\DeclareSymbolFont{tipa}{T3}{cmr}{m}{sl}
\SetSymbolFont{tipa}{bold}{T3}{cmr}{bx}{sl}
\DeclareMathSymbol{\kgf}{\mathord}{tipa}{'255}

\usepackage[T2A,OT1]{fontenc}
\makeatletter
\newcommand{\Zhe}{\mathord{\mathchoice{\mbox{\fontsize\tf@size\z@\usefont{T2A}{\rmdefault}{m}{n}{\CYRZH}}}{\mbox{\fontsize\tf@size\z@\usefont{T2A}{\rmdefault}{m}{n}{\CYRZH}}}{\mbox{\fontsize\sf@size\z@\usefont{T2A}{\rmdefault}{m}{n}{\CYRZH}}}{\mbox{\fontsize\ssf@size\z@\usefont{T2A}{\rmdefault}{m}{n}{\CYRZH}}}}}
\makeatother

\newenvironment{smallbmatrix}
  {\left[\begin{smallmatrix}}
  {\end{smallmatrix}\right]}

\usepackage{hyperref}

\title[Myers--Steenrod for Cartan geometries]{A Myers--Steenrod type theorem \\ for Cartan geometries}
\author{Jacob W. Erickson}

\begin{document}
\begin{abstract}We prove that an analogue of the Myers--Steenrod theorem in Riemannian geometry holds for Cartan geometries with effective model geometry $(G,H)$ if and only if the image of $H$ under the adjoint representation is closed in $\GLin(\mathfrak{g})$.\end{abstract}

\maketitle

\section{Introduction}
By a well-known theorem of Kobayashi \cite{Kobayashi1957}, the automorphism group of a Cartan geometry admits the structure of a Lie group in a natural way: it embeds as a closed submanifold of the principal bundle where the Cartan connection lives. However, while this is arguably the most natural topology for the automorphism group, it is not the only one that we can consider. In Riemannian geometry, for example, it is a classical result of Myers and Steenrod \cite{MyersSteenrod1939} that the isometry group of a Riemannian manifold, which coincides with the automorphism group of the corresponding Cartan geometry modeled on Euclidean geometry, is a Lie group with respect to the topology it inherits when treated as a subgroup of the homeomorphism group under the compact-open topology. Similar results have been obtained for affine geometries by Nomizu in \cite{Nomizu1953} and, more recently, for parabolic geometries by Frances and Melnick in \cite{FrancesMelnick2019}.

In this paper, we would like to extend these results to all effective Cartan geometries as follows; see Section \ref{prelim} below for notation and terminology.

\begin{theorem}\label{mainresult} For effective model geometries $(G,H)$, $\underline{\Aut}(\mathscr{G},\omega)$ is a closed subgroup of $\Homeo(\mathscr{G}/H)$ for every Cartan geometry $(\mathscr{G},\omega)$ of type $(G,H)$ if and only if $\Ad_H$ is a closed subgroup of $\GLin(\mathfrak{g})$.
\end{theorem}

In particular, when $(G,H)$ is effective and $\Ad_H$ is closed in $\GLin(\mathfrak{g})$, the natural topology on $\Aut(\mathscr{G},\omega)$ coming from embedding it as a closed submanifold of $\mathscr{G}$ coincides with the compact-open topology for the effective action of $\Aut(\mathscr{G},\omega)$ on the base manifold. Consequently, the natural topology also coincides with the various compact-open $C^k$ topologies inherited as a subgroup of $\Diff(\mathscr{G}/H)$ in this setting.

\section{Preliminaries}\label{prelim}
To start, we will recall some standard facts and definitions for Cartan geometries, as well as some more recent results on developments of paths following \cite{CompletenessPaper}. The standard references for Cartan geometries at time of writing are \cite{Sharpe1997} and \cite{CapSlovakPG1}.

\subsection{Background from Cartan geometries}\hfill \\
Cartan geometries are modeled on homogeneous geometries, along the lines of Klein's Erlangen program.

\begin{definition}A \emph{model geometry} (or \emph{model}) is a pair $(G,H)$, where $G$ is a Lie group and $H\leq G$ is a closed subgroup such that $G/H$ is connected.\end{definition}

\begin{definition}For a model $(G,H)$, a \emph{Cartan geometry of type $(G,H)$} on a (connected) smooth manifold $M$ is a pair $(\mathscr{G},\omega)$, where $\mathscr{G}$ is a principal $H$-bundle\footnote{Throughout, in an effort to keep the notation clean, we will always denote the quotient map of a principal $H$-bundle by $\quot{H}$, even when there are multiple principal $H$-bundles under consideration. The meaning should always be clear from context.} over $M$ and $\omega$ is a smooth $H$-equivariant $\mathfrak{g}$-valued 1-form on $\mathscr{G}$ such that, for each $\mathscr{g}\in\mathscr{G}$, $\omega_\mathscr{g}:T_\mathscr{g}\mathscr{G}\to\mathfrak{g}$ is a linear isomorphism and $\omega_\mathscr{g}(\tfrac{\mathrm{d}}{\mathrm{d}t}|_0(\mathscr{g}\exp(tY)))=Y$ for each $Y\in\mathfrak{h}$.\end{definition}

We will assume throughout that the base manifold $M\cong\mathscr{G}/H$ for each Cartan geometry $(\mathscr{G},\omega)$ under consideration is connected.

The geometric structure of the model geometry $(G,H)$ is encoded as a Cartan geometry as the Klein geometry of type $(G,H)$.

\begin{definition}For a model $(G,H)$, the \emph{Klein geometry of type $(G,H)$} is the Cartan geometry $(G,\MC{G})$ of type $(G,H)$ over $G/H$, where $\MC{G}$ is the \emph{Maurer--Cartan form} for $G$, with $(\MC{G})_g:=\Lt{g^{-1}*}:T_gG\to T_eG=\mathfrak{g}$ for each $g\in G$ and $\Lt{g}(g'):=gg'$.\end{definition}

The automorphisms of a Cartan geometry $(\mathscr{G},\omega)$, then, are precisely the principal bundle automorphisms of $\mathscr{G}$ that preserve the Cartan connection $\omega$.

\begin{definition}A \emph{(geometric) automorphism} of a Cartan geometry $(\mathscr{G},\omega)$ of type $(G,H)$ is an $H$-equivariant diffeomorphism $\alpha:\mathscr{G}\to\mathscr{G}$ such that $\alpha^*\omega=\omega$. We denote the group of all such automorphisms of $(\mathscr{G},\omega)$ by $\Aut(\mathscr{G},\omega)$.\end{definition}

Automorphisms of $(\mathscr{G},\omega)$ act freely on $\mathscr{G}$, and by a result of Kobayashi \cite[Theorem 6.10]{Kobayashi1957}, the orbit of $\Aut(\mathscr{G},\omega)$ through each element $\mathscr{e}\in\mathscr{G}$ is a closed submanifold, so we may naturally identify $\Aut(\mathscr{G},\omega)$ with these closed submanifolds to imbue it with the structure of a Lie group. For example, the automorphism group of the Klein geometry $(G,\MC{G})$ is isomorphic to $G$, since $\MC{G}$ is left-invariant by definition.

Because automorphisms are $H$-equivariant, each $\alpha\in\Aut(\mathscr{G},\omega)$ has a natural induced action $\underline{\alpha}$ on the base manifold $M\cong\mathscr{G}/H$ given by
\[\underline{\alpha}(\quot{H}(\mathscr{g})):=\quot{H}(\alpha(\mathscr{g})).\]
We will denote the image of $\Aut(\mathscr{G},\omega)$ under this action by $\underline{\Aut}(\mathscr{G},\omega)$, which we will view as a subgroup of $\Homeo(M)$ equipped with the compact-open topology. Note, however, that the action $\alpha\mapsto\underline{\alpha}$ is not necessarily injective: if $N$ is a normal subgroup of $G$ contained in $H$, then for each $n\in N$,
\[\underline{n}\quot{H}(g)=\quot{H}(ng)=\quot{H}(g(g^{-1}ng))=\quot{H}(g),\]
so $N$ is in the kernel of the action of $G=\Aut(G,\MC{G})$ on $G/H$. We can remove this problem by working with effective model geometries.

\begin{definition}We say that a model $(G,H)$ is \emph{effective} if and only if no nontrivial normal subgroup of $G$ is contained in $H$.\end{definition}

For effective Cartan geometries, the induced homomorphism $\alpha\mapsto\underline{\alpha}$ is always injective; see Theorem 3.5 from Chapter 5 of \cite{Sharpe1997}.

\subsection{Some tools from path developments}\hfill \\
While the base manifolds of Cartan geometries $(\mathscr{G},\omega)$ of type $(G,H)$ might not admit natural Riemannian metrics, we can always fix an inner product $\mathrm{g}$ on $\mathfrak{g}$ to build an \emph{$\omega$-constant metric} $\mathrm{g}_\omega$ on $\mathscr{G}$ given by $\mathrm{g}_\omega(\xi_1,\xi_2):=\mathrm{g}(\omega(\xi_1),\omega(\xi_2))$, analogous to how we can always build left-invariant Riemannian metrics on $G$. 

Following the ideas from Section 2.2 of \cite{CompletenessPaper}, we will equip $\Path_\mathscr{e}(\mathscr{G})$, the set of absolutely continuous paths $\gamma:[0,1]\to\mathscr{G}$ such that $\gamma(0)=\mathscr{e}$, with the topology such that the Darboux derivative map from $\Path_\mathscr{e}(\mathscr{G})$ to $L^1([0,1];\mathfrak{g})$ given by $\gamma\mapsto\omega(\dot{\gamma})$ is a continuous embedding, where the $L^1$ norm for $L^1([0,1];\mathfrak{g})$ is given by $\|f\|_{L^1}:=\int_0^1\|f(t)\|_\mathrm{g}\mathrm{d}t$.

\begin{definition}For a Cartan geometry $(\mathscr{G},\omega)$ of type $(G,H)$ and an absolutely continuous path $\gamma:[0,1]\to\mathscr{G}$, the \emph{development} of $\gamma$ is the unique path $\gamma_{\scriptscriptstyle G}\in\Path_e(G)$ such that $\omega(\dot{\gamma})=\MC{G}(\dot{\gamma}_{\scriptscriptstyle G})$.\end{definition}

By Corollary 2.11 in \cite{CompletenessPaper}, such developments are always well-defined, and the \emph{development map} $(\cdot)_G:\Path_\mathscr{e}(\mathscr{G})\to\Path_e(G)$ given by $\gamma\mapsto\gamma_{\scriptscriptstyle G}$ is a continuous embedding. In particular, if $(\gamma_i)\in\Path_\mathscr{e}(\mathscr{G})^\mathbb{N}$ is a sequence of paths converging 
in $\Path_\mathscr{e}(\mathscr{G})$ to some $\gamma_\infty\in\Path_\mathscr{e}(\mathscr{G})$, then $(\gamma_i)_{\scriptscriptstyle G}$ converges in $\Path_e(G)$ to $(\gamma_\infty)_{\scriptscriptstyle G}$.

Convergence in $\Path_\mathscr{e}(\mathscr{G})$ is stronger than uniform convergence, by Lemma 2.9 from \cite{CompletenessPaper}. As such, if a sequence of paths only converges uniformly---not necessarily converging with respect to the topology on $\Path_\mathscr{e}(\mathscr{G})$---then it is not clear whether the developments of those paths necessarily converge uniformly as well. However, if we bound the lengths of the paths, then we can show that development is, indeed, still continuous with respect to the topology of uniform convergence.

\begin{lemma}\label{C0devconv} If a sequence of absolutely continuous paths $\gamma_i\!:[0,1]\to\mathscr{G}$ converges uniformly to some absolutely continuous path $\gamma_\infty\!:[0,1]\to\mathscr{G}$ and the lengths of the $\gamma_i$ are uniformly bounded, then the developments $(\gamma_i)_G\in\Path_e(G)$ converge uniformly to $(\gamma_\infty)_G\in\Path_e(G)$.\end{lemma}
\begin{proof}For $r>0$ a uniform upper bound for the lengths of the $\gamma_i$, let $\ell_i:[0,1]\to[0,r)$ be the arclength along $\gamma_i$, so that $\ell_i(t)$ is the length of $\gamma_i|_{[0,t]}$, and let $s_i\in\Homeo([0,1])$ be given by
\[s_i(t):=\frac{t+\ell_i(t)}{1+\ell_i(1)},\]
so that the derivative $s_i'(t)=\frac{1+\ell_i'(t)}{1+\ell_i(1)}$ is defined almost everywhere and $s_i'\geq\tfrac{1}{1+r}$ wherever it is defined. Then, each $s_i^{-1}$ is $(1+r)$-Lipschitz, as are each $\gamma_i\circ s_i^{-1}$ and $(\gamma_i)_G\circ s_i^{-1}$, since
\begin{align*}\|\omega(\tfrac{\mathrm{d}}{\mathrm{d}t}\gamma_i\circ s_i^{-1}(t))\|_\mathrm{g} & =\tfrac{1+\ell_i(1)}{1+\ell_i'(s_i^{-1}(t))}\|\omega(\dot{\gamma}_i(s_i^{-1}(t)))\|_\mathrm{g} \\ & =\tfrac{1+\ell_i(1)}{1+\ell_i'(s_i^{-1}(t))}\ell_i'(s_i^{-1}(t))<1+\ell_i(1).\end{align*}
Passing to a subsequence if necessary, $s_i^{-1}$ therefore converges uniformly to some $(1+r)$-Lipschitz map $\phi:[0,1]\to[0,1]$ by Arzel\`{a}--Ascoli, and likewise $(\gamma_i)_G\circ s_i^{-1}$ converges uniformly to some $\eta\in\Path_e(G)$; since $\gamma_i$ already converges uniformly to $\gamma_\infty$, we also get that $\gamma_i\circ s_i^{-1}$ converges uniformly to the path $\gamma_\infty\circ\phi$. For all $t\in[0,1]$, we have that
\[\int_0^t(\gamma_i\circ s_i^{-1})^*\omega=\int_0^t((\gamma_i)_G\circ s_i^{-1})^*\MC{G},\]
so by uniform convergence of the paths, we also have
\[\int_0^t(\gamma_\infty\circ\phi)^*\omega=\int_0^t\eta^*\MC{G}.\]
Taking derivatives in $t$, this tells us that $\eta=(\gamma_\infty\circ\phi)_G=(\gamma_\infty)_G\circ\phi$, so $(\gamma_i)_G=((\gamma_i)_G\circ s_i^{-1})\circ s_i$ must converge uniformly to $(\gamma_\infty)_G$ because $\phi\circ s_i$ converges uniformly to the identity map.\mbox{\qedhere}\end{proof}

Finally, we will need a way to reverse the process of development.

\begin{definition}For a Cartan geometry $(\mathscr{G},\omega)$ of type $(G,H)$, the \emph{antidevelopment} from $\mathscr{e}\in\mathscr{G}$ of a path $\gamma\in\Path_e(G)$, when it exists, is the unique path $\mathscr{e}_\omega\gamma\in\Path_\mathscr{e}(\mathscr{G})$ whose development is $(\mathscr{e}_\omega\gamma)_{\scriptscriptstyle G}=\gamma$.\end{definition}

For example, given $X\in\mathfrak{g}$ and $\gamma:t\mapsto\exp(tX)$, the antidevelopment $\mathscr{e}_\omega\gamma$, whenever it exists, is given by the flow of the vector field $\omega^{-1}(X)$ through $\mathscr{e}$, so that $\mathscr{e}_\omega\gamma(t)=\exp(t\omega^{-1}(X))\mathscr{e}$. Since the development map $(\cdot)_G:\Path_\mathscr{e}(\mathscr{G})\to\Path_e(G)$ is a continuous embedding, every path in the image of $(\cdot)_G$ will have a well-defined antidevelopment.

\section{Bounds for the lengths of exponential paths in charts}
As part of our main result, we want to demonstrate that the limit (in the compact-open topology) of a sequence of geometric automorphisms acting on the base manifold, while merely continuous a priori, still comes from the action of an automorphism, and is therefore smooth. Perhaps \textit{the} prototypical example of an argument that accomplishes something like this is the usual proof that a continuous homomorphism of Lie groups is necessarily smooth, where we use the exponential map to recover smoothness from the way that the homomorphisms act on one-parameter subgroups. It is not too surprising, then, that the prior results of Myers--Steenrod \cite{MyersSteenrod1939}, Nomizu \cite{Nomizu1953}, and Frances--Melnick \cite{FrancesMelnick2019} all rely on exponential paths in some way. We, too, will utilize the behavior of exponential paths here, though without the additional reductive or parabolic structure those results used, we will need some other way to ensure they do not behave too wildly.

For this section, let us consider an arbitrary model $(G,H)$, and fix a complementary subspace $\mathfrak{m}\subseteq\mathfrak{g}$ to $\mathfrak{h}$. Such a choice of complementary subspace $\mathfrak{m}$ determines a chart around $\quot{H}(e)\in G/H$ whose inverse is given by restricting the map $\psi:\mathfrak{m}\to G/H$, $X\mapsto\quot{H}(\exp(X))$ to a neighborhood of $0\in\mathfrak{m}$ on which it is a diffeomorphism onto its image. We will examine the behavior of exponential paths in $\Path_e(G)$ inside these charts.

\begin{definition}For $Y\in\mathfrak{g}$, we will refer to the unique smooth path $y:[0,1]\to\mathfrak{m}$ such that $y(0)=0$ and $\quot{H}(\exp(tY))=\quot{H}(\exp(y(t)))$ for all $t\in[0,1]$ as the \emph{$\mathfrak{m}$-chart path} of $Y$.\end{definition}

Specifically, we want to find a criterion under which we can bound the lengths of these paths, with a view toward applying Lemma \ref{C0devconv} later.

\begin{lemma}\label{msc} For each $k$ and $R>0$, there exists an $n_R$ such that, if $p(T)$ is a monic polynomial of degree $k$ in $T$ with coefficients of absolute value at most $R$ and $f\in C^\infty([0,1])$ satisfies $p(\partial_t)f=0$, then $f$ has at most $n_R$ zeroes on $[0,1]$ if it is not identically $0$.\end{lemma}
\begin{proof}Suppose, by way of contradiction, that we have a sequence of polynomials $(p_i)$ of degree $k$ and a sequence $(f_i)$ of functions such that $p_i(\partial_t)f_i=0$ and $f_i$ has at least $ki$ zeroes but is not identically $0$. Rescaling the functions $f_i$ if necessary, we may assume that each of the $(k-1)$-jet vectors $(f_i(0),\partial_tf_i(0),\dots,\partial_t^{k-1}f_i(0))$ at $0$ has unit norm, so after passing to a subsequence, these $(k-1)$-jet vectors converge to a nonzero element of $\mathbb{R}^k$ and the polynomials $p_i$ converge to some $p_\infty$. By continuous dependence on parameters, the functions $f_i$ converge to some $f_\infty\in C^\infty([0,1])$ satisfying $p_\infty(\partial_t)f_\infty=0$ whose $(k-1)$-jet at $0$ converges to the (nonzero) limit of those of the $f_i$. For each $i$, there is a subinterval $I_i$ of length $\tfrac{1}{i}$ containing at least $k$ zeroes of $f_i$, so each $\partial_t^jf_i$ with $0\leq j\leq k-1$ admits a zero on $I_i$ (by Rolle's theorem from elementary calculus). After possibly passing to a further subsequence, the $I_i$ will converge to a point $\tau\in[0,1]$, so uniform convergence of the $(k-1)$-jets implies that $\partial_t^jf_\infty(\tau)=0$ for each $0\leq j\leq k-1$. But, since $p_\infty(\partial_t)f_\infty=0$, $f_\infty$ is uniquely determined by its $(k-1)$-jet at a point, so $f_\infty=0$, contradicting that the $(k-1)$-jet of $f_\infty$ at $0$ is nonzero.\mbox{\qedhere}\end{proof}

\begin{lemma}\label{shortexp} For every $r>0$, there exist $C>0$ and $\delta>0$ such that, if $Y\in\mathfrak{g}$ is such that $\ad_Y\in\mathrm{End}(\mathfrak{g})$ has spectral radius at most $r$, with $y\in\Path_0(\mathfrak{m})$ the $\mathfrak{m}$-chart path of $Y$ and $\gamma=\exp(y)\in\Path_e(G)$, then $\|y\|_{L^\infty}:=\max_{t\in[0,1]}\|y(t)\|_\mathrm{g}\leq\delta$ implies that $\|\MC{G}(\dot{\gamma})\|_{L^1}\leq C\|y\|_{L^\infty}$.\end{lemma}
\begin{proof}By the standard formula for the derivative of the exponential map,
\[\MC{G}(\dot{\gamma})=\sum_{i=0}^{+\infty}\tfrac{(-1)^i}{(i+1)!}\ad_y^i(\dot{y})=\dot{y}-\Phi(y)(\dot{y}),\]
where $\Phi(y)$ is a power series in $\ad_y$ with no constant term, so for $\delta\geq\|y\|_{L^\infty}$ sufficiently small, $\|\Phi(y)\|_\text{op}\leq C_0\|y\|_\mathrm{g}$ for some $C_0>0$ and
\[\|\MC{G}(\dot{\gamma})\|_\mathrm{g}\leq(1+C_0\|y\|_{L^\infty})\|\dot{y}\|_\mathrm{g}.\]

Let $\beta\in\Path_e(H)$ be the path given by $\beta(t):=\gamma(t)^{-1}\exp(tY)$, and let $\pi:[0,1]\to\mathfrak{g}^\vee\otimes\mathfrak{m}$, $t\mapsto\pi_t$ be the path of projections $\pi_t:\mathfrak{g}\to\mathfrak{m}$ along $\Ad_{\exp(tY)}\mathfrak{h}=\Ad_{\gamma(t)}\mathfrak{h}$, so that $\pi_t(X)$ is the unique element of $\mathfrak{m}\cap(X+\Ad_{\gamma(t)}\mathfrak{h})$; for $\delta$ sufficiently small, $\Ad_{\gamma(t)}\mathfrak{h}$ remains transverse to $\mathfrak{m}$ for all $t\in[0,1]$, so this definition makes sense. By the above, writing $\Phi_\mathfrak{m}(y):=\pi_0\circ\Phi(y)|_{\mathfrak{m}}$, we have $\pi_0(\MC{G}(\dot{\gamma}))=\dot{y}-\Phi_\mathfrak{m}(y)\dot{y}$ and $\|\Phi_\mathfrak{m}(y)\|_\text{op}\leq\tilde{C}_0\|y\|_\mathrm{g}$ for some $\tilde{C}_0>0$. On the other hand,
\[\MC{G}(\dot{\gamma}(t))=\MC{G}\left(\tfrac{\mathrm{d}}{\mathrm{d}t}\exp(tY)\beta(t)^{-1}\right)=\Ad_{\beta(t)}\left(Y-\MC{H}(\dot{\beta}(t))\right),\]
so $\pi_0(\MC{G}(\dot{\gamma}))=\pi_0(\Ad_\beta Y)=\pi_0(\Ad_{\gamma^{-1}}Y)$. Since
\[\Ad_{\gamma^{-1}}=\exp(-\ad_y)=\sum_{i=0}^{+\infty}\tfrac{(-1)^i}{i!}\ad_y^i=\mathds{1}-\ad_y(\mathds{1}-\Phi(y)),\]
setting $E_0:=\pi_0(\Ad_{\gamma^{-1}}-\mathds{1})|_\mathfrak{m}:[0,1]\to\mathrm{End}(\mathfrak{m})$ gives us
\[\pi_0(\Ad_{\gamma^{-1}}Y)=\pi_0(\Ad_{\gamma^{-1}}\pi(Y))=(\mathds{1}+E_0)\pi(Y)\]
with $\|E_0\|_\text{op}\leq2\tilde{C}_0\|y\|_\mathrm{g}$. Setting $E:=(\mathds{1}-\Phi_\mathfrak{m}(y))^{-1}(E_0+\Phi_\mathfrak{m}(y))$, so that for $\delta$ small enough that $\tilde{C}_0\delta\leq\tfrac{1}{2}$,
\begin{align*}\|E\|_\text{op} & \leq\|(\mathds{1}-\Phi_\mathfrak{m}(y))^{-1}\|_\text{op}(\|E_0\|_\text{op}+\|\Phi_\mathfrak{m}(y)\|_\text{op}) \\ & \leq 2\cdot(2\tilde{C}_0+\tilde{C}_0)\|y\|_\mathrm{g}=6\tilde{C}_0\|y\|_\mathrm{g},\end{align*}
it follows from $(\mathds{1}-\Phi_\mathfrak{m}(y))\dot{y}=\pi_0(\MC{G}(\dot{\gamma}))=(\mathds{1}+E_0)\,\pi(Y)$ that we can write $\dot{y}=(\mathds{1}+E)\,\pi(Y)$. For $C_1:=(1+C_0\delta)(1+6\tilde{C}_0)$, we therefore have
\[\|\MC{G}(\dot{\gamma})\|_{L^1}\leq(1+C_0\delta)\|\dot{y}\|_{L^1}\leq C_1\|\pi(Y)\|_{L^1}.\]

Now, fix nonzero $\xi\in\Lambda^m\mathfrak{m}$, $\zeta_0\in\Lambda^{\dim(\mathfrak{h})}\mathfrak{h}$, and $\mu\in\Lambda^{\dim(\mathfrak{g})}\mathfrak{g}^\vee$, and let $\zeta(t):=\Ad_{\exp(tY)}\cdot\zeta_0$; this path satisfies $\pi_t(Y)\wedge\zeta(t)=Y\wedge\zeta(t)$, since $\Ad_{\exp(tY)}\mathfrak{h}=\Ad_{\gamma(t)}\mathfrak{h}$. For each $\lambda\in\mathfrak{m}^\vee$, writing $\iota_\lambda\xi\in\Lambda^{m-1}\mathfrak{m}$ such that $v\wedge\iota_\lambda\xi=\lambda(v)\xi$ for all $v\in\mathfrak{m}$ and $\ell_\lambda\in\Lambda^{\dim(\mathfrak{h})}\mathfrak{g}^\vee$ such that $\ell_\lambda(\eta):=\mu(Y\wedge\iota_\lambda\xi\wedge\eta)$ for all $\eta\in\Lambda^{\dim(\mathfrak{h})}\mathfrak{g}$, we then have
\[\lambda(\pi_t(Y))=\frac{\ell_\lambda(\zeta(t))}{\mu(\xi\wedge\zeta(t))}.\]
In other words, $\lambda(\pi_t(Y))=0$ if and only if $\ell_\lambda(\zeta(t))=0$, and since $\partial_t^i\ell_\lambda(\zeta(t))=\ell_\lambda(\ad_Y^i\cdot\zeta(t))$, if $p_Y$ is the characteristic polynomial for the action of $\ad_Y$ on $\Lambda^{\dim(\mathfrak{h})}\mathfrak{g}$, then $p_Y(\partial_t)\ell_\lambda(\zeta(t))=0$ by Cayley--Hamilton. The coefficients of $p_Y$ are bounded in terms of the spectral radius of $\ad_Y$, so by Lemma \ref{msc}, there is some $n_r$ such that $\ell_\lambda(\zeta(t))$, hence $\lambda(\pi_t(Y))$, has at most $n_r$ zeroes on $[0,1]$.

Let $\{e_i\}$ be a $\mathrm{g}$-orthonormal basis of $\mathfrak{m}$ with dual basis $\{e_i^\vee\}$, so that for $v\in\mathfrak{m}$, $\|v\|_\mathrm{g}\leq\sum_i|e_i^\vee(v)|$. On each of the (at most $n_r+1$) maximal open subintervals $(t_0,t_1)\subseteq[0,1]$ on which $e_i^\vee(\pi_t(Y))$ is either positive or negative,
\begin{align*}\int_{t_0}^{t_1}|e_i^\vee(\pi_t(Y))|\,\mathrm{d}t & =\left|\int_{t_0}^{t_1}e_i^\vee(\pi_t(Y))\,\mathrm{d}t\right| \\ &=\left|e_i^\vee\left(\int_0^{t_1}\pi_t(Y)\,\mathrm{d}t\right)-e_i^\vee\left(\int_0^{t_0}\pi_t(Y)\,\mathrm{d}t\right)\right| \\ & =|e_i^\vee(w(t_1))-e_i^\vee(w(t_0))|\leq 2\|w\|_{L^\infty}\end{align*}
for the path $w(t):=\int_0^t\pi_\tau(Y)\mathrm{d}\tau$,
so $\int_0^1|e_i^\vee(\pi_t(Y))|\,\mathrm{d}t\leq 2(n_r+1)\|w\|_{L^\infty}$ and $\|\pi(Y)\|_{L^1}\leq 2m(n_r+1)\|w\|_{L^\infty}$. But $\pi(Y)=\dot{y}-E\pi(Y)$, so
\begin{align*}\|w\|_{L^\infty}
& =\max_{t\in[0,1]}\left\|y(t)-\!\int_0^t \!E(\tau)\pi_\tau(Y)\,\mathrm{d}\tau\right\|_\mathrm{g} \\
& \leq\|y\|_{L^\infty}+6\tilde{C}_0\|y\|_{L^\infty}\|\pi(Y)\|_{L^1} \\
& \leq\|y\|_{L^\infty}+6\tilde{C}_0\|y\|_{L^\infty}(2m(n_r+1)\|w\|_{L^\infty}).\end{align*}
Choosing $\delta>0$ small enough that $12m(n_r+1)\tilde{C}_0\delta\leq\tfrac{1}{2}$, we then have $\|w\|_{L^\infty}\leq 2\|y\|_{L^\infty}$ and
\begin{align*}\|\MC{G}(\dot{\gamma})\|_{L^1} & \leq (1+C_0\delta)\|\dot{y}\|_{L^1}\leq C_1\|\pi(Y)\|_{L^1} \\ & \leq 2m(n_r+1)C_1\|w\|_{L^\infty}\leq 4m(n_r+1)C_1\|y\|_{L^\infty}.\mbox{\qedhere}\end{align*}
\end{proof}

\begin{proposition}\label{shortbound} In a Cartan geometry $(\mathscr{G},\omega)$ of type $(G,H)$ over $M$, let $\mathscr{g}\in\mathscr{G}$ and $r>0$. For every $\varepsilon>0$, there exist neighborhoods $\mathscr{K}$ of $\mathscr{g}$ and $U$ of $\quot{H}(\mathscr{g})\in M$ such that, if $Y\in\mathfrak{g}$ with $\ad_Y$ of spectral radius at most $r$ and $\mathscr{g}'\in\mathscr{K}$ so that $\quot{H}(\exp(t\omega^{-1}(Y))\mathscr{g}')\in U$ for all $t\in[0,1]$, then the $\mathfrak{m}$-chart path $y\in\Path_0(\mathfrak{m})$ for $Y$ satisfies $\|y\|_{L^\infty}\leq\varepsilon$.\end{proposition}
\begin{proof}Suppose, by way of contradiction, that there exist a shrinking\linebreak family of open sets $U_i\supset U_{i+1}$ in $M$ with intersection $\cap_i U_i=\{\quot{H}(\mathscr{g})\}$, a sequence $(\mathscr{g}_i)\in\mathscr{G}^\mathbb{N}$ converging to $\mathscr{g}$, and elements $Y_i\in\mathfrak{g}$ satisfying $\quot{H}(\exp(t\omega^{-1}(Y_i))\mathscr{g}_i)\in U_i$ for each $i$, each with $\ad_{Y_i}$ of spectral radius at most $r$, such that the $\mathfrak{m}$-chart paths $y_i\in\Path_0(\mathfrak{m})$ all have $\|y_i\|_{L^\infty}>\varepsilon$. By shrinking $\varepsilon$ if necessary, we may assume that, for the $C$ and $\delta$ determined by $r$ in Lemma \ref{shortexp}, $\varepsilon\leq\delta$ and the closed ball of radius $2C\varepsilon$ around $\mathscr{g}$ with respect to the $\omega$-constant metric $\mathrm{g}_\omega$ is compact.

Let $\tau_i\in[0,1)$ be the last time that $\|y_i(t)\|_\mathrm{g}\leq\varepsilon$ for all $t\leq\tau_i$. Then, $\tau_iY_i$ has spectral radius at most $\tau_i r<r$, with corresponding $\mathfrak{m}$-chart path $\tilde{y}_i$ given by $\tilde{y}_i(t):=y_i(\tau_it)$; since $\|\tilde{y}_i\|_{L^\infty}=\varepsilon\leq\delta$, Lemma \ref{shortexp} tells us that, for $\tilde{\gamma}_i:=\exp(\tilde{y}_i)\in\Path_e(G)$, $\|\MC{G}(\dot{\tilde{\gamma}}_i)\|_{L^1}\leq C\varepsilon$. In particular, the antidevelopments $(\mathscr{g}_i)_\omega\tilde{\gamma}_i$ have lengths bounded by $C\varepsilon$ and, for all sufficiently large $i$, they are contained in the compact ball of radius\linebreak $2C\varepsilon$ around $\mathscr{g}$. Given this length bound and the fact that the paths are eventually contained in a compact ball, we can utilize the same reparametrization trick with the $s_i\in\Homeo([0,1])$ from Lemma \ref{C0devconv} to apply Arzel\`{a}--Ascoli and show that, after passing to a subsequence if necessary, the paths $(\mathscr{g}_i)_\omega\tilde{\gamma}_i\circ s_i^{-1}$ must converge uniformly to some path $\eta\in\Path_\mathscr{g}(\mathscr{G})$, which means the developments $((\mathscr{g}_i)_\omega\tilde{\gamma}_i\circ s_i^{-1})_G=\tilde{\gamma}_i\circ s_i^{-1}$ must converge uniformly to $\eta_G$. But, since the $U_i$ shrink to $\quot{H}(\mathscr{g})$ and
\[\quot{H}((\mathscr{g}_i)_\omega\tilde{\gamma}_i(t))=\quot{H}(\exp(t\,\omega^{-1}(\tau_iY_i))\mathscr{g}_i)\in U_i,\]
the limit path $\quot{H}(\eta)$ would need to be the constant path at $\quot{H}(\mathscr{g})\in M$, hence $\eta_G\in\Path_e(H)$. Thus, $\|\tilde{y}_i\|_{L^\infty}$ must converge to $0$, contradicting that $\|\tilde{y}_i\|_{L^\infty}=\varepsilon$.\mbox{\qedhere}\end{proof}

\section{Proof of the main result}
Now, we will prove Theorem \ref{mainresult}. Throughout, let us suppose that $(G,H)$ is an effective model geometry.

\subsection{Necessity of \texorpdfstring{$\Ad_H$}{AdH} being closed}\hfill\\
To prove necessity, it is sufficient to show that, if $\Ad_H$ is \textit{not} closed, then the image of $\Aut(G,\MC{G})\simeq G$ in $\Homeo(G/H)$ is not closed either. Therefore, let us suppose that there is a sequence $(b_i)\in H^\mathbb{N}$ such that $(\Ad_{b_i})$ converges to some $B\in\Aut(\mathfrak{g})\leq\GLin(\mathfrak{g})$ with $B\not\in\Ad_H$.

For $X_1,\dots,X_n\in\mathfrak{g}$,
\[\underline{b_i}\big(\quot{H}(\exp(X_1)\cdots\exp(X_n))\big)=\quot{H}(\exp(\Ad_{b_i}X_1)\cdots\exp(\Ad_{b_i}X_n)),\]
so since every element of $G=G^\circ H$ is of the form $\exp(X_1)\cdots\exp(X_n)h$ for some $X_j\in\mathfrak{g}$ and $h\in H$, $(\underline{b_i})$ converges to the homeomorphism $f\in\Homeo(G/H)$ given by
\[f\big(\quot{H}(\exp(X_1)\cdots\exp(X_n))\big):=\quot{H}(\exp(B(X_1))\cdots\exp(B(X_n))).\]
But then, $f(\quot{H}(e))=\quot{H}(e)$, so if there were some $b_\infty\in G$ such that $\underline{b_\infty}=f$, then we would need to have $b_\infty\in H$ and $\Ad_{b_\infty}=B$, which would contradict that $B\not\in\Ad_H$.

\subsection{Sufficiency of \texorpdfstring{$\Ad_H$}{AdH} being closed}\hfill \\
Now, let us suppose that $\Ad_H$ is closed in $\GLin(\mathfrak{g})$, and that $(\mathscr{G},\omega)$ is a Cartan geometry of type $(G,H)$ over a smooth manifold $M$. We want to show that $\underline{\Aut}(\mathscr{G},\omega)$ is a closed subgroup of $\Homeo(M)$. To do this, we will use a strategy similar to the core of the argument in \cite{FrancesMelnick2019} for parabolic geometries, using development and the length bounds above to avoid relying on additional structure from the model.

Consider a sequence $(\alpha_i)\in\Aut(\mathscr{G},\omega)^\mathbb{N}$, and suppose that there is some $f\in\Homeo(M)$ such that $\underline{\alpha_i}\rightarrow f$ in the compact-open topology. For $\mathscr{e}\in\mathscr{G}$ and $\mathscr{f}\in\quot{H}^{-1}(f(\quot{H}(\mathscr{e})))$, we can choose a \emph{ballast sequence}\footnote{These are referred to as ``holonomy sequences'' in \cite{FrancesMelnick2019}, though this name is clearly untenable in the long term, as they have nothing to do with the actual holonomy of the geometry. We follow the terminology used in \cite{EnsnaringPaper}.} $(b_i)\in H^\mathbb{N}$ for $(\alpha_i)$ at $\mathscr{e}$, so that $\alpha_i(\mathscr{e}_i)b_i^{-1}$ converges to $\mathscr{f}$ in $\mathscr{G}$ for some $\mathscr{e}_i\rightarrow\mathscr{e}$, since $\underline{\alpha_i}(\quot{H}(\mathscr{e}_i))\rightarrow f(\quot{H}(\mathscr{e}))=\quot{H}(\mathscr{f})$. Our strategy is to show that some subsequence of $(b_i)$ converges in $H$: if $b_i\rightarrow b_\infty\in H$, then $\alpha_i(\mathscr{e})\rightarrow\mathscr{f}b_\infty$, so because the orbit $\Aut(\mathscr{G},\omega)\mathscr{e}$ is closed in $\mathscr{G}$, there must be some $\alpha_\infty\in\Aut(\mathscr{G},\omega)$ such that $\alpha_\infty(\mathscr{e})=\mathscr{f}b_\infty$ and $\underline{\alpha_\infty}=f$.

Following \cite{FrancesMelnick2019}, let us say that $(f_i)\in\Homeo(M)^\mathbb{N}$ is \emph{equicontinuous at $x\in M$} if and only if, for each sequence $(x_i)$ with $x_i\rightarrow x$, $f_i(x_i)$ converges to the same point of $M$.

\begin{lemma}If $(b_i)\in H^\mathbb{N}$ is a ballast sequence for $(\alpha_i)\in\Aut(\mathscr{G},\omega)^\mathbb{N}$ at $\mathscr{e}\in\mathscr{G}$, so that there exist $\mathscr{e}_i\rightarrow\mathscr{e}$ such that $\alpha_i(\mathscr{e}_i)b_i^{-1}\rightarrow\mathscr{f}$, and $\underline{\alpha_i}\rightarrow f\in\Homeo(M)$, then for some open neighborhood $W$ of $0$ in $\mathfrak{g}$, $(\underline{b_i})\in\Homeo(G/H)^\mathbb{N}$ is equicontinuous at each point of $\quot{H}(\exp(W))$.\end{lemma}
\begin{proof}Let us pick $r>0$ and $W$ so that, for all $X\in W$, $\exp(\omega^{-1}(X))\mathscr{e}_i$ is well-defined for all sufficiently large $i$ and $\ad_X$ has spectral radius at most $r$. We want to show that, for each sequence $(X_i)\in W^\mathbb{N}$ converging to $X\in W$, $\underline{b_i}\quot{H}(\exp(X_i))$ converges and the limit depends only on $X$.

Let $Y_i:=\Ad_{b_i}X_i$, with corresponding $\mathfrak{m}$-chart paths $y_i\in\Path_0(\mathfrak{m})$ and $\gamma_i:=\exp(y_i)\in\Path_e(G)$. Further, let $\mathscr{f}_i:=\alpha_i(\mathscr{e}_i)b_i^{-1}$, so that for all sufficiently large $i$,
\begin{align*}\exp(t\omega^{-1}(Y_i))\mathscr{f}_i & =\exp(t\omega^{-1}(\Ad_{b_i}X_i))(\alpha_i(\mathscr{e}_i)b_i^{-1}) \\ & =\big(\!\exp(t\omega^{-1}(X_i))\alpha_i(\mathscr{e}_i)\big)b_i^{-1} \\ & =\alpha_i(\exp(t\omega^{-1}(X_i))\mathscr{e}_i)b_i^{-1}\end{align*}
is well-defined for all $t\in[0,1]$. Since $\underline{\alpha_i}\to f$,
\[\quot{H}((\mathscr{f}_i)_\omega\gamma_i(t))=\quot{H}(\exp(t\omega^{-1}(Y_i))\mathscr{f}_i)=\underline{\alpha_i}\quot{H}(\exp(t\omega^{-1}(X_i))\mathscr{e}_i)\]
converges uniformly to $f(\quot{H}(\exp(t\omega^{-1}(X))\mathscr{e}))$. Choosing $\varepsilon>0$ and shrinking $W$ if necessary, we may assume that, for all sufficiently large $i$, $\quot{H}(\exp(t\omega^{-1}(Y_i))\mathscr{f}_i)$ is in the neighborhood $U$ of $\quot{H}(\mathscr{f})$ determined by Proposition \ref{shortbound}; since $\ad_{Y_i}=\Ad_{b_i}\circ\ad_{X_i}\circ\Ad_{b_i}^{-1}$ has the same spectral radius as $\ad_{X_i}$, it then follows from Lemma \ref{shortexp} that the paths $(\mathscr{f}_i)_\omega\gamma_i$ have length bounded above by $C\varepsilon$ for some $C>0$. Therefore, using the same reparametrization trick with the $s_i$ from Lemma \ref{C0devconv}, we can again apply Arzel\`{a}--Ascoli to show that, after possibly passing to a subsequence, $(\mathscr{f}_i)_\omega\gamma_i\circ s_i^{-1}$ converges uniformly to some $\eta\in\Path_\mathscr{f}(\mathscr{G})$, hence $\gamma_i\circ s_i^{-1}$ converges uniformly to $\eta_G\in\Path_e(G)$. In particular,
\[\quot{H}(\gamma_i(s_i^{-1}(1)))=\quot{H}(\gamma_i(1))=\underline{b_i}\quot{H}(\exp(X_i))\]
converges to $\quot{H}(\eta_G(1))$, and because $\quot{H}(\eta)$ is a reparametrization of $t\mapsto f(\quot{H}(\exp(t\omega^{-1}(X))\mathscr{e}))$, the limit $\quot{H}(\eta_G(1))$ only depends on $X$.\mbox{\qedhere}\end{proof}

By the same argument, we can also show that $(\underline{b_i}^{-1})$ is equicontinuous at each point in a neighborhood of $\quot{H}(e)$ in $G/H$, since $(b_i^{-1})$ is a ballast sequence for $(\alpha_i^{-1})$ at $\mathscr{f}$, with $\mathscr{f}_i=\alpha_i(\mathscr{e}_i)b_i^{-1}\rightarrow\mathscr{f}$ and
\[\alpha_i^{-1}(\mathscr{f}_i)b_i=\alpha_i^{-1}(\alpha_i(\mathscr{e}_i)b_i^{-1})b_i=\mathscr{e}_i\rightarrow\mathscr{e}\in\quot{H}^{-1}(f^{-1}(\quot{H}(\mathscr{f}))).\]
In particular, both $(\underline{b_i})$ and $(\underline{b_i}^{-1})$ are equicontinuous at every point sufficiently close to the origin $\quot{H}(e)\in G/H$.

\begin{lemma}For a (locally) effective model $(G,H)$, if $(b_i)\in H^\mathbb{N}$ is such that $(\underline{b_i})$ and $(\underline{b_i}^{-1})$ are equicontinuous at each point in a neighborhood of $\quot{H}(e)$ in $G/H$, then $\{\Ad_{b_i}\}$ is relatively compact in $\GLin(\mathfrak{g})$.\end{lemma}
\begin{proof}To start, suppose toward contradiction that $\Ad_{b_i}$ is not bounded. Denoting by $\|\cdot\|$ the Frobenius norm on $\mathrm{End}(\mathfrak{g})$ induced by the inner product $\mathrm{g}$ on $\mathfrak{g}$, let $\tau_i:=\|\Ad_{b_i}\|^{-1}$, so that for some subsequence, $\tau_i^{-1}=\|\Ad_{b_i}\|\rightarrow +\infty$. Then, passing to a further subsequence if necessary, $\tau_i\Ad_{b_i}$ converges to some $B\in\mathrm{End}(\mathfrak{g})$ with $\|B\|=1$.

Let us consider a point $\quot{H}(g)\in G/H$ close enough to $\quot{H}(e)$ that, for $\underline{b_i}^{-1}\quot{H}(g)\to\quot{H}(g')$, $(\underline{b_i})$ is equicontinuous at $\quot{H}(g')$. We may choose $g'_i\in b_i^{-1}gH$ with $g'_i\rightarrow g'$, so that $\underline{b_i}\quot{H}(g'_i)=\quot{H}(b_ib_i^{-1}g)=\quot{H}(g)$ and $\tilde{b}_i:=g^{-1}b_ig'_i\in H$. Then, for every $u_i\rightarrow e$ in $G$, $g'_iu_i\rightarrow g'$, so by equicontinuity of $(\underline{b_i})$ at $\quot{H}(g')$,
\[\underline{\tilde{b}_i}\quot{H}(u_i)=\underline{g}^{-1}\underline{b_i}\quot{H}(g'_iu_i)\rightarrow\underline{g}^{-1}\quot{H}(g)=\quot{H}(e),\]
hence $(\underline{\tilde{b}_i})$ is equicontinuous at $\quot{H}(e)$. In particular, for each $X\in\mathfrak{g}$, $\exp(\tau_iX)\rightarrow e$, so
\[\underline{\tilde{b}_i}\quot{H}(\exp(\tau_iX))=\quot{H}\big(\exp(\tau_i\Ad_{g^{-1}}\circ\Ad_{b_i}\circ\Ad_{g'_i}(X))\big)\]
converges to
\[\quot{H}\big(\exp(\Ad_{g^{-1}}\circ\,B\circ\Ad_{g'}(X))\big)=\quot{H}(e).\]
But then, this tells us that $B(\mathfrak{g})$ is an $\Ad_G$-invariant subspace of $\mathfrak{h}$, so $B(\mathfrak{g})=\{0\}$ by (local) effectiveness, contradicting that $\|B\|=1$. Thus, $\Ad_{b_i}$ is bounded, and repeating the argument for $(b_i^{-1})$, we also have that $\Ad_{b_i^{-1}}$ is bounded, so $\{\Ad_{b_i}\}$ is relatively compact in $\GLin(\mathfrak{g})$.\mbox{\qedhere}\end{proof}

From here, we can use the effectiveness of $(G,H)$ to show that a subsequence of the ballast sequence $(b_i)\in H^\mathbb{N}$ converges. Indeed, note that the homomorphism $\Ad|_H:H\to\GLin(\mathfrak{g})$ must be injective when $(G,H)$ is effective, because if $b\in H$ satisfies $\Ad_b=\mathrm{id}_\mathfrak{g}$, then for every $g=\exp(X_1)\cdots\exp(X_n)h\in G^\circ H=G$,
\begin{align*}\underline{b}\,\quot{H}(g) & =\quot{H}(\exp(\Ad_b X_1)\cdots\exp(\Ad_b X_n)bh) \\ & =\quot{H}(\exp(X_1)\cdots\exp(X_n)h(h^{-1}bh))=\quot{H}(g),\end{align*}
so $b=e$. The kernel $\ker(\Ad|_H)$, then, is trivially compact, so $\Ad_H$ being closed in $\GLin(\mathfrak{g})$ is equivalent to the homomorphism $\Ad|_H$ being a proper map. Thus, $\{b_i\}$ is relatively compact in $H$ because $\{\Ad_{b_i}\}$ is relatively compact in $\GLin(\mathfrak{g})$, so it has a convergent subsequence.

\section*{Acknowledgements}
I am especially grateful to Karin Melnick and Charles Frances for the inspiration they have given me on this topic; at this supposed end of the ``age of heroes'' in mathematics, I hope you both know I considered you worthy of such a title. I would also like to thank an anonymous reviewer at SIGMA, for suggesting the underline notation for the automorphisms of the base manifold during a previous publication.

A version of Claude (Opus 5.5) was used in proof-reading this paper, and it provided several helpful comments, such as pointing out that the limit $\phi$ of the $s_i$ in Lemma \ref{C0devconv} is not necessarily a homeomorphism, as I had originally convinced myself. It also helped to fill a gap in my argument bounding how much exponential paths can ``wiggle'' in the $\mathfrak{m}$-charts; while I wrote both Lemma \ref{msc} and Lemma \ref{shortexp} and claim the requisite academic responsibility for their accuracy, the current form of Lemma \ref{shortexp} is a notable modification of my original argument, and Lemma \ref{msc} was introduced following a suggestion from Claude.

\bibliographystyle{plain}
\bibliography{erickson-refs}

@book{CapSlovakPG1,
    author={{\v{C}}ap, Andreas and Slov\'{a}k, Jan},
    title={{P}arabolic {G}eometries {I}: {B}ackground and {G}eneral {T}heory},
    series={Mathematical Surveys and Monographs},
    volume={154},
    publisher={Amer. Math. Soc.},
    address={Providence, RI},
    year={2009}
}

@book{Sharpe1997,
    author={Sharpe, R. W.},
    title={{D}ifferential {G}eometry: {C}artan's {G}eneralization of {K}lein's {E}rlangen {P}rogram},
    series={Graduate Texts in Mathematics},
    volume={166},
    publisher={Springer-Verlag},
    address={New York, NY},
    year={1997}
}

@article{EnsnaringPaper,
    author={Erickson, Jacob W.},
    title={Holonomy of parabolic geometries near isolated higher-order fixed points},
    journal={SIGMA},
    volume={22},
    number={084},
    year={2026}
}

@misc{CompletenessPaper,
    author={Erickson, Jacob W. and McKay, Benjamin},
    title={Inequivalence of the various notions of completeness for {C}artan geometries},
    howpublished={arXiv:2606.00354},
    year={2026}
}

@article{Kobayashi1957,
    author={Kobayashi, Shoshichi},
    title={Theory of connections},
    journal={Ann. Mat. Pura Appl.},
    volume={43}, pages={119-194},
    year={1957}
}

@article{Nomizu1953,
    author={Nomizu, Katsumi},
    title={On the group of affine transformations of an affinely connected manifold},
    journal={Proc. Amer. Math. Soc.},
    volume={4}, pages={816--823},
    year={1953}
}

@article{FrancesMelnick2019,
    author={Frances, Charles and Melnick, Karin},
    title={Topology of automorphism groups of parabolic geometries},
    journal={Geom. Topol.},
    volume={23}, number={1}, pages={135--169},
    year={2019}
}

@article{MyersSteenrod1939,
    author={Myers, S. B. and Steenrod, N. E.},
    title={The group of isometries of a {R}iemannian manifold},
    journal={Ann. Math.},
    volume={40}, number={2}, pages={400--416},
    year={1939}
}

\end{document}